\documentclass[twoside, 12pt]{article}
\usepackage[english]{babel}
\usepackage{epsfig}
\usepackage{amssymb,amsmath,amsfonts,soul,amsthm,enumerate}
\usepackage{amsfonts}
\usepackage{amsmath}
\usepackage{graphicx}
\usepackage{amsthm}
\usepackage[cp1251]{inputenc}
\usepackage[T2A]{fontenc}
\usepackage{mathrsfs}
\newtheorem{theorem}{Theorem}[section]

\newtheorem{remark}{Remark}

\numberwithin{equation}{section}

\usepackage{color,booktabs}
\usepackage{standalone,tikz,pgfplots}
\pgfplotsset{compat=1.18}
\usetikzlibrary{arrows.meta,positioning,shapes.geometric}
\definecolor{prismblue}{RGB}{38,92,150}
\definecolor{prismgreen}{RGB}{56,128,92}
\definecolor{n21}{HTML}{636EFA}
\definecolor{n31}{HTML}{EF553B}
\definecolor{n41}{HTML}{00CC96}
\definecolor{n61}{HTML}{AB63FA}
\definecolor{n83}{HTML}{FFA15A}
\definecolor{n100}{HTML}{19D3F3}
\newcommand{\R}{\mathbb{R}}
\newcommand{\Om}{\Omega}
\newcommand{\M}{\mathcal{M}}
\newcommand{\Maj}{\mathfrak{M}}
\newcommand{\majpart}{\mathfrak{m}}
\newcommand{\norm}[2][]{\left\|#2\right\|_{#1}}
\newcommand{\grad}{\nabla}
\newcommand{\diver}{\operatorname{div}}

\sethlcolor{yellow}
\def\be{\begin{equation*}}
	\def\ee{\end{equation*}}
\def\yz{y^*}
\def\pz{p^*}
\def\lam{{\lambda}}
\def\IntO{\int\limits_\Omega}
\def\IntM{\int\limits_{\mathcal M}}

\title{A  posteriori estimates for variational problems\\ with thin obstacles}
\author{D.E.~Apushkinskaya, S.S~Borunov, S.I.~Repin}

\begin{document}

\maketitle
	\sloppy
	\hyphenrules{english}

	\begin{quote}
		\small
		\noindent {\bf Abstract.}
		This paper addresses guaranteed accuracy control for approximate solutions of nonlinear
		variational problems. We consider the elliptic variational inequality associated with the thin
		obstacle problem. Such problems belong to the class of free boundary models: the contact set
		between the solution and the obstacle is not known in advance, which substantially complicates
		both the construction of numerical approximations and the analysis of their accuracy.
		
		We propose a method for constructing fully computable functional a posteriori estimates
		of the error between an approximate solution and the exact minimizer of the variational problem.
		The estimates are independent of the method used to obtain the approximate solution and hold
		for any energy-admissible function. In two dimensions, a special stream function representation
		of the admissible flux automatically enforces the required differential relations and yields
		an error majorant that is convenient to evaluate numerically. Numerical examples 
		demonstrate
		efficiency of the proposed estimates to the verification of finite element approximations
		and the identification of regions requiring mesh refinement.
	\end{quote}

	\section{\large Problem setting}	
	Let $\Om$ be an open, connected, and bounded domain in $\R^d$ with Lipschitz boundary $\partial\Om$. By
	$\M$ we denote a smooth closed $(d-1)$-dimensional manifold in $\Om$ that divides $\Om$
	into two Lipschitz subdomains $\Om_1$ and $\Om_2$. Throughout the paper
	$L^2(\Om)$ denotes the space of square-integrable measurable scalar functions on $\Om$,
	$Y^* :=L^2(\Om;\R^d)$ is the corresponding space of vector-valued functions, and $H^k(\Om)$ is the Sobolev space of functions having square integrable generalised derivatives up to the order $k$.
	Henceforth the Sobolev space $H^1(\Omega)$ is denoted by $V $ and $V_0$ denotes the subspace of $V $ containing  functions vanishing on $\partial\Omega$.	
	Since no ambiguity arises, the norms in $L^2(\Om)$ and $L^2(\Om;\R^d)$ are both denoted by $\norm[\Om]{\cdot}$.

	For prescribed functions $\psi\colon\M\to\R$ and $\varphi\colon\partial\Om\to\R$
	satisfying the compatibility condition $\varphi\geq\psi$ on $\M\cap\partial\Om$,
	we consider the following variational Problem ${\mathcal P}$:
	find $u\in K$ such that
	\begin{equation}
		\label{ProblemP}
		J(u)=\inf\limits_{v\in K}J(v),\qquad	J(v):=\frac12\int_{\Om}|\grad v|^2\,dx,
	\end{equation}
	where
	$$
	K=\{v\in H^1(\Om):\ v\geq \psi\text{ on }\M\cap\Om,\ v=\varphi\text{ on }\partial\Om\},
	$$
	and the obstacle $\psi$ is assumed to be sufficiently  smooth.	
	
	We assume that $\varphi\in H^{1/2}(\partial\Om)$. This assumption ensures that the boundary value $\varphi$
	admits an $H^1(\Omega)$ extension to the whole domain $\Om$, which is denoted by $v_\varphi$.
	Hence functions satisfying the prescribed boundary conditions belong to the set
	$$
	V_\varphi=\bigl\{v=v_\varphi+v_0:\ v_0\in V_0\bigr\}.
	$$

	Problem ${\mathcal P}$ is a {\em thin obstacle problem} associated with the functional $J$.
	It differs from the classical obstacle problem, in which the constraint $v\geq\psi$ is imposed on the entire $\Om$. In two dimensions, this model describes the equilibrium of an elastic membrane
	over a thin object~\cite{richardson-1978}. The well-known Signorini problem~\cite{caffarelli-1979},
	in which the thin obstacle lies on the boundary of the domain, belongs to the same class of mathematical models.
	Similar models arise in continuum mechanics, for example in thermal control problems and in the analysis
	of flow through semipermeable walls associated with osmosis~\cite{duvaut-lions-1976}.
	Thin obstacle problems also arise in financial mathematics when the stochastic dynamics of the underlying
	asset exhibit jumps~\cite{cont-tankov-2004,silvestre-2007,petrosyan-shahgholian-uraltseva-2012}.
	
	Problem ${\mathcal P}$ can be formulated as a variational inequality. The mathematical analysis of variational inequalities
	goes back to the classical work of Lions and Stampacchia~\cite{lions-stampacchia-1967}.
	Existence and uniqueness of the minimizer $u\in K$ was established in ~\cite{lions-stampacchia-1967,friedman-1988,kinderlehrer-stampacchia-2000}.
	For smooth $\M$ and $\psi$, it is also known that 
	~(see \cite{caffarelli-1979,uraltseva-1985,athanasopoulos-caffarelli-2006,petrosyan-shahgholian-uraltseva-2012})
	$$u\in C^{1,\alpha}_{\mathrm{loc}}(\Om_1\cup\Om_2\cup\M)\quad\text{ for}\quad
	0<\alpha\leq1/2.
	$$
	This optimal regularity ensures that $\partial u/\partial \mathbf n_1$ and $\partial u/\partial \mathbf n_2$
	belong to $L^2(\M)$, where $\mathbf n_1$ and $\mathbf n_2$ denote the outward unit normals
	to $\Om_1$ and $\Om_2$ on $\M$, respectively.
	
	The minimizer $u$ satisfies the equation 
	\begin{equation}
		\label{con1}
		\Delta u=0\qquad\text{ in }\;\Om \setminus \M
	\end{equation}
	and the conditions
	\begin{equation}
		\label{con2}
		u-\psi\geq0,
		\qquad
		\left[\frac{\partial u}{\partial \mathbf n}\right]_\M\geq0,
		\qquad
		(u-\psi)\left[\frac{\partial u}{\partial \mathbf n}\right]_\M=0\quad \text{on}\;\M,
	\end{equation}
	where 
	$$
	\left[\frac{\partial u}{\partial \mathbf n}\right]_\M(x):=
	\frac{\partial u\mid_{\Omega_1}}{\partial \mathbf n_1}+\frac{\partial u\mid_{\Omega_2}}{\partial \mathbf n_2}\qquad\text{for}\;x\in \M,
	$$
	i.e., $\bigl[\cdot\bigr]_\M$ denotes the jump in the normal derivative across the thin obstacle.
	
	Problem $\mathcal P$ is a free boundary problem because
	$\mathcal M$ consists of two subsets 
	$$
	\mathcal{M}^u_{0}=\bigl\{x\in\M\,\mid\ u(x)>\psi(x)\bigr\}\quad
	\text{and}\quad
	\mathcal{M}^u_{\psi}=\bigl\{x\in\M\,\mid u(x)=\psi(x)\bigr\},
	$$ 
	whose configurations are unknown a priori.
	This fact essentially complicates both the theoretical analysis and  numerical approximations.
	In quantitative analysis, an approximation $v$ and the sets 
	$$
	\mathcal{M}^v_{0}=\bigl\{x\in\M\,\mid\ v(x)>\psi(x)\bigr\}\quad
	\text{and}\quad
	\mathcal{M}^v_{\psi}=\bigl\{x\in\M\,\mid v(x)=\psi(x)\bigr\}
	$$ 	
	are used in place of the unknown exact solution $u$ and unknown sets $\M_0^u$, $\M_\psi^u$.
	Therefore, it is the problem of assessing the accuracy that inevitably arises after an approximation $v$ has
	been computed.
	
	One of the earliest contributions to accuracy control for approximate solutions of variational
	inequalities is~\cite{falk-1974}, which established an a priori error estimate for finite element
	approximations of the classical obstacle problem. It provides an asymptotic error bound in terms of a small parameter,
	usually the characteristic mesh size, and is mainly of theoretical significance.
	Since nonlinear problems are generally solved using adaptive computational techniques,
	the 1980s and 1990s saw a growing need for a posteriori indicators that could guide mesh adaptation
	to the features of the solution, which is especially important in free boundary problems.
	This issue has been studied by many authors (see, e.g.,~\cite{braess-carstensen-hoppe-2007,johnson-1992}
	and the references therein).
	A posteriori indicators exploit special properties of the approximations (such as Galerkin orthogonality),
	additional regularity of the exact solutions, and special post-processing procedures,
	which typically involve regularizing the approximate solution or its components.
	
	In most cases, a posteriori indicators provide useful information for adapting the finite-dimensional
	approximation space, but do not guarantee accuracy control for a broad class of approximations.
	This need is addressed by a different type of a posteriori estimate, obtained by analyzing
	the functional relations that define the generalized solution of the problem.
	These estimates are independent of the method used to obtain the approximate solution and hold
	for any energy-admissible approximation. They are commonly referred to as {\em functional a posteriori error estimates}.
	For nonlinear variational problems, such estimates were derived in~\cite{repin-1997,repin-2000},
	and for variational inequalities with obstacles in~\cite{repin-2003}.
	In~\cite{apushkinskaya-repin-2020}, estimates of this type were established for the variational
	obstacle problem associated with the biharmonic operator, whereas~\cite{apushkinskaya-repin-2022}
	used a different, nonvariational method to derive guaranteed and fully computable error bounds
	for the parabolic obstacle problem.
	
	The most general approach to deriving functional a posteriori estimates relies on integral relations
	known as a posteriori error identities. These identities allow the distance to the solution to be
	estimated in the metric most natural for the problem under consideration.
	For the classical obstacle problem, a posteriori error identities and the corresponding estimates
	were studied in~\cite{repin-book-2008,repin-valdman-2018}, and for the $p$-Laplacian obstacle problem
	in~\cite{apushkinskaya-novikova-repin-2024}.

	Problem~${\mathcal P}$ differs significantly from the problems studied in the above publications  in that the obstacle
	is supported on a manifold of dimension $d-1$. Therefore, to construct fully computable
	and practically efficient majorants
	of the distance between the minimizer $u$ and an arbitrary  function $v\in K$, it is necessary to take into account specific properties of the exact solution and its approximations.
	To the best of the authors' knowledge, this issue was previously addressed only
	in ~\cite{apushkinskaya-repin-2018} and ~\cite{darovskaya-2026}.

	In the present paper, we focus our attention on the case $d=2$, which is the most
	interesting in the context of variational problems with thin obstacles.
	Taking advantage of this fact yields simpler estimates that are more convenient to compute.
	We consider a two-dimensional elliptic variational inequality with a thin obstacle and derive
	a functional a posteriori estimate in terms of two stream functions $\Phi_1$ and $\Phi_2$
	defined in the subdomains $\Om_1$ and $\Om_2$.
	The admissible field is represented as $q^*=\operatorname{rot}\Phi_i$, and the multiplier on the obstacle
	is expressed through the tangential derivative of the jump $[\Phi]$. We derive a computable majorant
	$\Maj_\Phi$ that bounds $\norm[\Om]{\grad(v-u)}^2$ by the sum of the volume term
	$\norm[\Om]{\grad v-q^*}^2$ and a contact contribution on $\M$.
	We prove that the stream function formulation reduces the construction of an admissible flux
	to a scalar problem without compromising the guaranteed nature of the estimate.
	
	These estimates can be evaluated using only the problem data (which are known a priori) and known functions
	(in particular, the approximate solution).  We outline that explicit
	knowledge of the  exact solution is not used at any stage so that the estimates are
	fully computable. This fact is illustrated by
	numerical experiments presented in  Section~\ref{sec:examples}, which demonstrate 
	practical applicability
	of the a posteriori estimates derived.  Finally, we note that the
	method suggested
	is applicable for other variational problems where the functions (\ref{ProblemP}) is replaced
	by a convex and continuous functional.

	\section{A posteriori estimates}	
	Problem $\mathcal P$ can be represented in the form of a saddle point
	problem. There are different ways to do this.
	First of all we define the set
	$$
	\lambda\in\Lambda:=\{\lambda\in L^2(\M):\ \lambda(x)\geq0\text{ almost everywhere on }\M\}
	$$
	and the functional
	$$
	J_\lambda(v):=J(v)-\int_{\M}\lambda(v-\psi)\,d\mu.
	$$
	It is easy to see that
	$$
	\sup_{\lambda\in\Lambda}J_\lambda(v)
	=J(v)-\inf_{\lambda\in\Lambda}\int_{\M}\lambda(v-\psi)\,d\mu
	=
	\begin{cases}
		J(v), & \text{if }v\geq\psi\text{ on }\M,\\
		+\infty, & \text{otherwise}.
	\end{cases}
	$$
	Hence,
	\begin{equation}
		\label{Jlam}
		J(u)=\inf_{v\in K}J(v)=\inf_{v\in V_\varphi}\sup_{\lambda\in\Lambda}J_\lambda(v).
	\end{equation}
	
	The functional $J_\lambda$ generates the variational Problem ${\mathcal P}_\lambda$:
	find $u_\lambda\in V_\varphi$ such that
	\begin{equation*}
		J_\lambda(u_\lambda)=\inf_{v\in V_\varphi}J_\lambda(v).
	\end{equation*}
	Notice that $V_\varphi$ is an affine subspace of the Hilbert space $H^1(\Om)$ and $J_\lambda$ is a quadratic
	functional. Therefore,  Problem ${\mathcal P}_\lambda$ is uniquely solvable for every $
	\lambda\in\Lambda$ due to known results in the calculus of variations (e.g., see \cite{ekeland-temam}, \cite{lions-stampacchia-1967}).
	
	Analysis of the problem (\ref{Jlam}) and its dual problem leads to the following assertion.

	\begin{theorem}[\cite{apushkinskaya-repin-2018}]
		For any $v\in K$, the distance to the minimizer $u$ satisfies the estimate
		\begin{equation*}
			\norm[\Om]{\grad(v-u)}^2
			\leq
			\norm[\Om]{\grad v-y^*}^2
			+2\int_{\M}\lambda(v-\psi)\,d\mu
		\end{equation*}
		where $\lambda\in \Lambda$ and $y^*\in Y^*$ are arbitrary functions
		such that 
		\begin{equation*}
			\label{QzM}
			(\lam,y^*)\in Q^*_\M:=\left\{(\yz,\lam)\in Q^*\,
			\mid\,\int_\Omega\yz\cdot\nabla w_0 dx=\int_{\mathcal M}\lam w_0 d\mu
			\quad\forall w_0\in V_0\right\}.
		\end{equation*}
	\end{theorem}

	Below we use a somewhat different saddle point setting of Problem $\mathcal P$
	in order to get a more general estimate.

	Let $Q^*=Y^* \times \Lambda$
	and
	$L:Q^*\times V_\varphi \rightarrow {\mathbb R}$ 
	be  defined by the relation
	\be
	L(\yz,\lam;v)=\IntO(\yz\cdot\nabla v-\frac12|\yz|^2)dx-\IntM \lam(v-\psi)d\mu.
	\ee
	Lagrangian $L$ generates two functionals
	\be
	J(v)=\sup\limits_{(\yz,\lam)\in Q^*}L(\yz,\lam;v)=\sup\limits_{\lam\in \Lambda}J_\lam(v)
	\quad\text{and}\quad
	I^*(\yz,\lam)=\inf\limits_{v\in V_\varphi}L(\yz,\lam;v),
	\ee
	where
	\be
	I^*(\yz,\lam)=
	\left\{
	\begin{array}{ll}
		\IntO(\yz\cdot\nabla  v_\varphi-\frac12|\yz|^2)dx-\IntM \lam( v_\varphi-\psi)d\mu
		& (\yz,\lam)\in Q^*_{\mathcal M}\\
		-\infty\; &(\yz,\lam)\not\in Q^*_{\mathcal M}
	\end{array}
	\right.
	\ee

	The set $Q^*_{\M}$ consists of functions satisfying (in the generalized sense)
	the equation $\diver y^*=0$ in the subdomains $\Om_1$ and $\Om_2$ and the relation
	\begin{equation}
		\label{yzn}
		\bigl[y^*\cdot \mathbf n\bigr]_\M=\lambda\quad\text{ on}\; M
	\end{equation}
	that links $y^*$ and $\lambda$.
	
	In this setting, Problem $\mathcal P$ has the minimax form
	\be
	J(u)=\inf\limits_{v\in V_\varphi}J(v)=
	\inf\limits_{v\in V_\varphi}\sup\limits_{\yz\in Q^*}L(\yz,\lam;v).
	\ee
	The corresponding dual	Problem ${\mathcal P}^*$ is to find $(\pz,\bar\lam)\in Q^*$ such that
	\be
	I^*(\pz,\bar\lam)=\sup\limits_{\yz\in Q^*}I^*(\yz,\lam)=
	\sup\limits_{\yz\in Q^*}\inf\limits_{v\in V_\varphi}L(\yz,\lam;v).
	\ee
	
	Existence of the saddle point, i.e., existence of $(\pz,\bar\lam)\in Q^*$
	and $u\in V_\varphi$ such that		
	\begin{equation*}
		L(\yz,\lam;u)\leq L(\pz,\bar\lam;u)\leq L(\pz,\bar\lam;v)\qquad
		\forall v\in V_\varphi,\;(\yz,\lam)\in Q^*
	\end{equation*}	
	follows from well known results in convex analysis 
	(e.g., see \cite{ekeland-temam}).
	
	Let $\pz=\nabla u$. In view of (\ref{con1}) and (\ref{con2})
	\be
	\IntO\nabla u\cdot \nabla w_0 dx
	=\int\limits_{\mathcal M}\left[\frac{\partial u}{\partial n}\right]_\M w_0d\mu
	=\int\limits_{{\mathcal M}^u_\psi}\left[\frac{\partial u}{\partial n}\right]_\M w_0d\mu.
	\ee
	Therefore, $(\pz,\bar\lam)\in Q^*_{\mathcal M}$ if we set 
	(see (\ref{con2}))
	$$
	\bar\lam:=\left[\pz\cdot n\right]_\M=\left[\frac{\partial u}{\partial n}\right]_\M\geq 0.
	$$
	Since $u_0:=u-v_\varphi\in V_0$, we have
	
	\begin{multline}
		\label{eqv}
		I^*(\pz,\bar\lambda)=
		\IntO(\pz\cdot\nabla  v_\varphi-\frac12|\pz|^2)dx-\IntM \bar\lam( v_\varphi-\psi)d\mu\\=
		\IntO(\pz\cdot\nabla ( v_\varphi+u_0)-\frac12|\pz|^2)dx-\IntM \bar\lam( v_\varphi+u_0-\psi)d\mu\\
		=\IntO(\pz\cdot\nabla u-\frac12|\pz|^2)dx-\IntM \bar\lam(u-\psi)d\mu=\frac12\|\nabla u\|^2=J(u).
	\end{multline}
	From (\ref{eqv}) it follows that 
	\be
	\inf\limits_{v\in V_\varphi}\sup\limits_{\yz\in Q^*}L(\yz,\lam;v)=
	\sup\limits_{\yz\in Q^*}\inf\limits_{v\in V_\varphi} L(\yz,\lam;v)=L(\pz,\bar\lam;u)
	\ee
	what means that $(\pz,\bar\lam;u)$ is the saddle point.
	
	Now, we can deduce the basic error relation that follows from the minimax
	setting of Problem $\mathcal P$.
	\begin{theorem}
		\label{Th2}
		For any $v\in V_\varphi$ and any $(\yz,\lam)\in Q^*_{\mathcal M}$,
		it holds
		\begin{multline}
			\label{IDmain}
			\frac12\|\nabla(v-u)\|^2+\frac12\|\pz-\yz\|^2+\int\limits_{\M^v_0}\bigl[\pz\cdot n\bigr]_{\M}\,(v-\psi)d\mu\\
			\leq
			\frac12\|\nabla v-\yz\|^2+\int\limits_{\M^v_0}\bigl[y^*\cdot n\bigr]_{\M}\,(v-\psi)d\mu=:{\mathfrak M}(v,y^*,\lam).
		\end{multline}
	\end{theorem}
	\begin{proof}	
		We use the algebraic identity
		\begin{equation}
			\label{id1}
			\frac12\|\nabla(v-u)\|^2+\frac12\|\pz-\yz\|^2=
			\frac12\|\nabla v-\yz\|^2-\IntO(\pz-\yz)\cdot\nabla(v-u)dx.
		\end{equation}
		Since $v-u\in V_0$ and $\pz,\yz\in 	Q^*_{\mathcal M}$, the volume
		integral in (\ref{id1})  can be reduced to the integral over $\mathcal M$
		\begin{equation}
			\label{id2}
			\IntO(\yz-\pz)\cdot\nabla(v-u)dx=\IntM \lambda (v-u)d\mu-\IntM\bar \lambda (v-u)d\mu.
		\end{equation}
		Notice that
		\begin{equation*}
			\IntM\lam (v-u)d\mu\leq \IntM\lam(v-\psi)d\mu
		\end{equation*}
		and
		\begin{equation}
			\label{id3}
			\IntM\bar\lam(v-u)d\mu=\IntM\bar\lam(v-\psi)d\mu-\IntM\bar\lam(u-\psi)d\mu.
		\end{equation}
		Since
		\be
		\IntM \bar\lam(u-\psi)d\mu=\int\limits_{{\mathcal M}^u_0}
		\left[
		\frac{\partial u}{\partial n}
		\right]_\M(u-\psi) d\mu=0,
		\ee
		the last integral in (\ref{id3}) vanishes and we conclude that
		\begin{equation}
			\label{id4}
			\IntO(\yz-\pz)\cdot\nabla(v-u)dx\leq \IntM\lam(v-\psi)d\mu-\IntM\bar\lam(v-\psi)d\mu.
		\end{equation}
		From (\ref{id1}), (\ref{id2}), and (\ref{id4}), it follows that
		\begin{multline*}
			\frac12\|\nabla(v-u)\|^2+\frac12\|\pz-\yz\|^2+\IntM\bar\lam(v-\psi)d\mu\\
			\leq
			\frac12\|\nabla v-\yz\|^2+\IntM \lam(v-\psi)d\mu.
		\end{multline*}
		We recall (\ref{yzn}) and arrive at (\ref{IDmain}).
	\end{proof}
	\begin{remark}
		\rm
		The right hand side of (\ref{IDmain}) is directly computable once $v$ and $y^*$ are found.
		The left hand side of (\ref{IDmain}) consists of three nonnegative terms. The first and the second term
		have clear meaning: they show errors associated with $v$ and $\yz$, respectively. Notice that
		$$
		\IntM\bar\lam(v-\psi)d\mu=\int\limits_{{\M}^v_0}\left[
		\frac{\partial u}{\partial n}
		\right]_\M(v-\psi)d\mu.
		$$
		Hence this integral vanishes if ${\M}^u_0\subset {\M}^v_0$. In other words, this term can be viewed
		as a certain measure of the error that arises because the coincidence set ${\M}^v_\psi$
		defined by the known function $v$ may not coincide with the exact set ${\M}^u_\psi$. If the set ${\M}^v_\psi$
		contains ${\M}^u_\psi$, then the term vanishes. A posteriori error estimates derived
		for the classical obstacle problem contain similar terms (see \cite{repin-valdman-2018}).
		
		It is natural to set $\lambda=0$ on $\M^v_0$. Then the integral in the right--hand side of (\ref{IDmain}) vanishes
		and we arrive at the estimate
		\begin{multline}
			\label{INQ}
			\|\nabla(v-u)\|^2+\|\pz-\yz\|^2+2\int\limits_{\M^v_0}\bigl[\pz\cdot n\bigr]_{\M}\,(v-\psi)d\mu
			\leq
			\|\nabla v-\yz\|^2.
		\end{multline}
		Note that (\ref{INQ}) also follows from the estimates derived in \cite{darovskaya-2026} by a different method.
	\end{remark}
	\begin{remark}
		\rm
		Theorem~\ref{Th2}  can be regarded as a generalization of the so-called hypercircle estimate
		originally derived in~\cite{prager-synge-1947}
		and  for problems of linear elasticity using mainly mechanical 
		argumentation. 	This estimate owes its name
		due  to later geometric interpretations. In modern mathematical terminology,
		estimates of this type follow from orthogonal 
		decompositions of the corresponding function spaces.
		
		For example, consider the linear problem $\Delta u+f=0$ in $\Omega$ 
		with $u=\varphi$ on $\partial\Omega$.
		Helmholtz orthogonal decomposition of $L_2(\Omega,{\mathbb R}^d)$ yields the estimate
		(e.g., see Chapter~2 of~\cite{repin-book-2008})
		\begin{equation}
			\label{hyp}
			\|\nabla(v-u)\|^2+\|y^*-p^*\|^2\;=\;
			\|\grad v-y^*\|^2,
		\end{equation}
		where $y^*$ is an arbitrary function in the set
		\begin{equation*}
			Q^*_f:=
			\left\{y^*\in Y^* \, \middle|\,
			\int_{\Om}y^*\cdot\grad w\,dx=
			\int_{\Om}f w\,dx\quad \forall w\in V_0
			\right\}.
		\end{equation*}
		We note that in  \cite{mikhlin-1964}
		analogous estimates were derived by a different method.
		It is easy to see that~\eqref{IDmain} reduces to~\eqref{hyp}
		if the obstacle is removed (we can formally set  $\psi=-\infty$) and $f=0$.
		In this case, the integrals over $\mathcal M$ in~\eqref{IDmain} 
		vanish so that $Q^*_f$ and $Q^*_{\M}$ coincide.
	\end{remark}
	
	
	From a practical standpoint, the main drawback of~\eqref{hyp}, (\ref{IDmain})
	and other similar relations is the complexity of the set of admissible
	functions, which in our case is the set $Q^*_\M$.
	In~\cite{apushkinskaya-repin-2018}, this difficulty was overcome using duality methods
	from the calculus of variations. It was proven that
	for any $v\in K$,  $\beta>0$, and any 
	$y^*\in H(\Om_{1,2},\operatorname{div})$ such that $[y^* \cdot \mathbf n]_\M \in \Lambda$,
	the following estimate holds:
	\begin{multline}
		\|\nabla(v-u)\|^2_\Om
		\leq
		(1+\beta)\norm[\Om]{\grad v-y^*}^2 +(1+\beta^{-1})\left(\sum_{i=1}^{2}C_{F,\Om_i}\norm[\Om_i]{\diver y^*}\right)^2 \\
		+2\int_{\M}[y^*\cdot\mathbf n]_\M(v-\psi)\,d\mu=:\Maj(v,y^*,\beta),
		\label{eq:maj-AR}
	\end{multline}
	where $C_{F,\Om_i}$ are constants in the Friedrichs inequalities and
	\begin{equation*}
		H(\Om_{1,2},\operatorname{div})
		:=\{y^*\in L^2(\Om;\R^d):{}\diver(y^*|_{\Om_i})\in L^2(\Om_i),\ i=1,2,\;
		[y^*\cdot\mathbf n]_\M\in L^2(\M)\}.
		\label{def:h-div-space}
	\end{equation*}
	
	
	%
	
	Below, we use another approach that 
	exploits specific
	features of the nonlinear free boundary problem under consideration, 
	namely the fact that the obstacle has zero Lebesgue measure in ${\mathbb R}^d$. 
	On this way, we obtain a new estimate, which is fully computable and much simpler
	than (\ref{eq:maj-AR}).
	In Section 5, all estimates are compared in series of numerical tests.

	\section{\large Another form of the majorant $\Maj(v,y^*)$}
	
	Consider the case $d=2$. 
	Let $f_1$ and $f_2$ denote the restrictions of $f$ to the sets $\Om_1$ and $\Om_2$, respectively.
	Similar notation is used for other
	scalar- or vector-valued functions.
	Let
	\begin{equation}
		y^*_{1}=\left(\frac{\partial\Phi_1}{\partial x_2},-\frac{\partial\Phi_1}{\partial x_1}\right)
		\quad\text{and}\quad
		y^*_{2}=\left(\frac{\partial\Phi_2}{\partial x_2},-\frac{\partial\Phi_2}{\partial x_1}\right),
		\label{eq:stream-representation}
	\end{equation}
	where  $\Phi_i: \Om_i \to \mathbb{R}$, $i=1,2$ are differentiable functions 
	defined in the respective subdomains.
	Since,
	\be
	\int_{\Om} y^*\cdot\nabla w\,dx\,dy
	=\int_{\M} \left[y^*\cdot \mathbf n\right]_\M w\,d\mu\quad \forall w\in V_0
	\ee
	the condition $(\yz,\lam)\in Q^*_\M$ is reduced to
	\begin{equation}
		\left[ y^* \cdot \mathbf n \right]_\M = \lambda,
		\label{eq:jump-condition}
	\end{equation}
	where $\mathbf n=(n_1,n_2)$ is the unit normal to $\M$ oriented  from $\Om_1$ to $\Om_2$. Then
	$\boldsymbol \tau=(-n_2,n_1)$ is the consistently oriented tangent vector.
	If $[\Phi]:=\Phi_1-\Phi_2$,  then ~\eqref{eq:jump-condition} has the form
	\begin{equation}
		\lambda
		=\frac{\partial[\Phi]}{\partial x_2} n_1-\frac{\partial[\Phi]}{\partial x_1} n_2
		=\grad[\Phi]\cdot\boldsymbol \tau
		=\frac{\partial}{\partial\boldsymbol	\tau}(\Phi_1-\Phi_2).
		\label{eq:lambda-tangential}
	\end{equation}
	Thus, the condition $\lambda\geq0$ reads
	\begin{equation}
		\frac{\partial}{\partial\boldsymbol\tau}(\Phi_1-\Phi_2)\geq 0\quad\text{on }\M.
		\label{eq:nonnegative}
	\end{equation}
	In other words,  the condition $\lambda\geq0$ reduces to monotonicity of the stream function jump along the obstacle.
	
	%
		%
	
	%

	In view of~\eqref{eq:jump-condition} and~\eqref{eq:lambda-tangential}, Theorem~\ref{Th2} now takes the following form.
	\begin{theorem}
		Let $v\in K$, and let scalar functions $\Phi_1 \in H^2(\Om_1)$ and
		$\Phi_2 \in H^2(\Om_2)$ satisfy \eqref{eq:nonnegative}
		and $\Phi_1(x)=\Phi_2(x)$ if $x\in \M^v_0$.		Then
		\begin{multline}
			\|\nabla(v-u)\|^2+\|\pz-\yz\|^2+2\int\limits_{\M^v_0}\bigl[\pz\cdot n\bigr]_{\M}\,(v-\psi)d\mu\\
			\leq 
			\sum\limits^2_{i=1}\int_{\Om_{i}}\Bigl(\left|\frac{\partial v}{\partial x_1} 
			+\frac{\partial\Phi_i}{\partial x_2}\right|^{2}
			+\left|\frac{\partial v}{\partial x_2} -\frac{\partial\Phi_i}{\partial x_1}\right|^{2}\Bigr)dx\,dy 
			=: \Maj_\Phi(v,\Phi, \psi).
			\label{eq:maj-divless}
		\end{multline}
		\label{th:flux-maj}
	\end{theorem}
	It is easy to see that $\Maj_{\Phi}(v,\,\Phi, \psi)$ is a nonnegative functional of its arguments.
	It vanishes if and only if $v=u$, $\yz=\pz$ and $\M^v_\psi=\M^u_\psi$.
	
	Estimate~\eqref{eq:maj-divless} shows that constructing the majorant $\Maj_\Phi$ is reduced
	to choosing two scalar functions $\Phi_1$ and $\Phi_2$. They are determined up to additive constants,
	which, therefore, may be chosen conveniently. A practical way of doing this is discussed in the next section.


	\begin{remark}
		{\rm
			An analogous construction is possible in three dimensions, $d=3$.
			In this case, the scalar stream function is replaced by a vector potential
			\[
			\boldsymbol\Phi=\{\boldsymbol\Phi_1,\boldsymbol\Phi_2\},
			\qquad
			\boldsymbol\Phi_i\colon \Om_i\to\R^3
			\quad i=1,2.
			\]
			and define $y^*=\{y^*_1, y^*_2\}$ by the relation
			\begin{equation}
				y^*_i=\operatorname{rot}\boldsymbol\Phi_i,
				\qquad x\in\Om_i,
				\quad i=1,2.
				\label{eq:y-3d}
			\end{equation}
			Then
			$
			\diver y^*_i
			=\diver(\operatorname{rot}\boldsymbol\Phi_i)=0$ in
			$\Om_i$
			and, as in the two-dimensional case, the principal admissibility constraint on the field
			is transferred from a condition in the volume to a compatibility condition for the normal component
			on the thin obstacle. However, for $d = 3$, representation~\eqref{eq:y-3d} is 
			more difficult for practical computations.
		}
	\end{remark}
	\begin{remark}
		
		{\rm
			If the functional $J(v)$ in problem ${\mathcal P}$ is defined by
			$$
			J(v)=\frac12\int_\Om |\nabla v|^2\,dx\,dy
			-\int_\Om fv\,dx\,dy,
			$$
			then the admissibility condition for the dual field changes. In this case, we need to satisfy the condition
			$$
			\diver y^*+f=0
			\qquad \text{in }\Om_1\text{ and }\Om_2
			$$
			this complication does not lead to essential difficulties.
			Let $q_f^*$ be a certain field such that
			$
			\diver q_f^*+f=0.
			$
			Then admissible fields are presented by the relation
			$
			y^*=\{y_1^*,\; y_2^* \}+q_f^*$,
			where $y^*_1,\; y^*_2$ are given by~\eqref{eq:stream-representation}.
		}
	\end{remark}

	\section{\large Verification of the estimates}
	\label{sec:examples}
	
	\subsection{Algorithm for computing the a posteriori estimates}
	
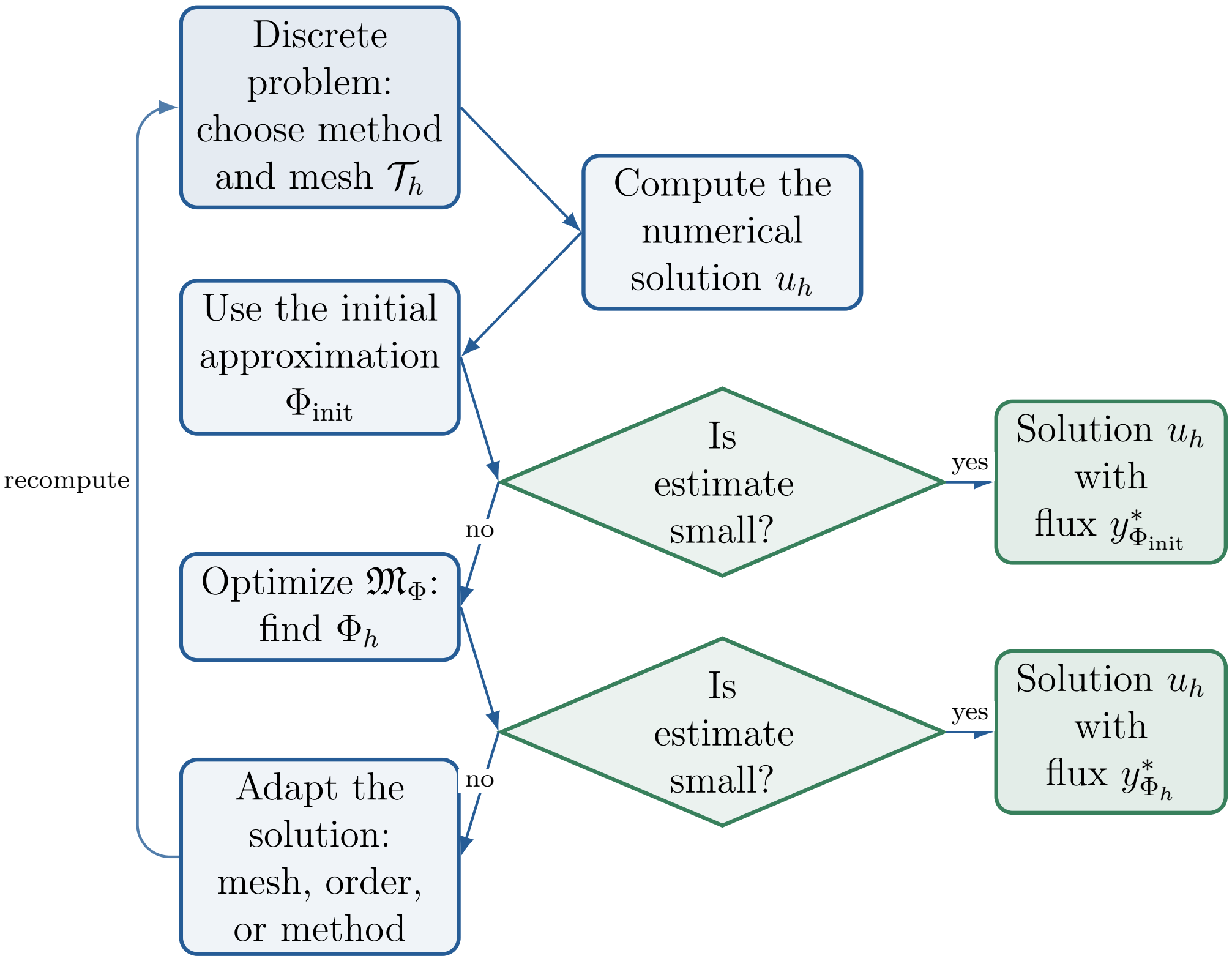
\begin{figure}[h]
		\centering
		\begin{minipage}{155mm}
		\centering
		\begin{tikzpicture}[
			procstep/.style={rectangle, rounded corners=5pt, draw=prismblue, very thick, fill=prismblue!7, align=center, text width=2.72cm, minimum height=0.68cm, inner sep=4pt},
			startstep/.style={rectangle, rounded corners=5pt, draw=prismblue, very thick, fill=prismblue!12, align=center, text width=2.72cm, minimum height=0.68cm, inner sep=4pt},
			decision/.style={diamond, aspect=2.35, draw=prismgreen, very thick, fill=prismgreen!10, align=center, text width=1.48cm, inner sep=1pt},
			stop/.style={rectangle, rounded corners=5pt, draw=prismgreen, very thick, fill=prismgreen!14, align=center, text width=2.20cm, minimum height=0.62cm, inner sep=4pt},
			arrow/.style={-{Latex[length=2.2mm]}, thick, draw=prismblue},
			looparrow/.style={-{Latex[length=2.2mm]}, thick, draw=prismblue!80, rounded corners=10pt},
			label/.style={font=\scriptsize, inner sep=2pt, fill=white}
			]
			
			\node[startstep] (setup) at (-4.35,0) {Discrete problem:\\ choose method and mesh $\mathcal{T}_h$};
			\node[procstep] (solve) at (0,-1.35) {Compute the numerical solution $u_h$};
			\node[procstep] (estimateFast) at (-4.35,-2.70) {Use the initial approximation\\ $\Phi_{\mathrm{init}}$};
			\node[decision] (fastOk) at (0,-4.05) {Is \\estimate small?};
			\node[procstep] (optFlux) at (-4.35,-5.40) {Optimize $\Maj_\Phi$:\\ find $\Phi_{h}$};
			\node[decision] (optOk) at (0,-6.75) {Is \\estimate small?};
			\node[procstep] (adapt) at (-4.35,-8.10) {Adapt the solution:\\ mesh, order, or method};
			\node[stop] (stopFast) at (4.20,-4.05) {Solution $u_h$ \\
				with \\flux $y^\ast_{\Phi_{\mathrm{init}}}$};
			\node[stop] (stopOpt) at (4.20,-6.75) {Solution $u_h$ \\ with \\flux $y^\ast_{\Phi_{h}}$};
			
			\draw[arrow] (setup.east) -- (solve.west);
			\draw[arrow] (solve.west) -- (estimateFast.east);
			\draw[arrow] (estimateFast.east) -- (fastOk.west);
			\draw[arrow] (fastOk.east) -- node[label, above] {yes} (stopFast.west);
			\draw[arrow] (fastOk.west) -- node[label, above] {no} (optFlux.east);
			\draw[arrow] (optFlux.east) -- (optOk.west);
			\draw[arrow] (optOk.east) -- node[label, above] {yes} (stopOpt.west);
			\draw[arrow] (optOk.west) -- node[label, above] {no} (adapt.east);
			\draw[looparrow] (adapt.west) -- ++(-0.45,0) |- node[label, pos=0.25, left] {recompute} (setup.west);
		\end{tikzpicture}
	\end{minipage}
		\caption{Flowchart for computing the a posteriori estimate}
		\label{fig:aposteriori-algorithm}
	\end{figure}

	We use the following procedure to estimate how far a computed solution is from the exact solution. The input data are the domain $\Om$, the manifold $\M$, the boundary values $\varphi$, and the obstacle function $\psi$. We build a triangular mesh that follows $\M$ and choose how to approximate the solution and the stream functions on this mesh. Figure~\ref{fig:aposteriori-algorithm} summarizes the procedure and shows how to improve the estimate if needed.

	\vspace{1cm}
	
	The procedure has up to four steps:
	\begin{enumerate}
		\item \textbf{Compute an approximate solution.} The estimate does not dictate how we obtain the approximation: any method may be used, provided its result $v$ satisfies the obstacle restriction and boundary conditions, that is, $v\in K$. In our numerical example, we use the finite element approximation. We find $v = u_h$ using coordinate ralaxation \cite{glowinski-lions-tremolieres-1981}.
		
		\item \textbf{Choose an initial flux and evaluate the bound.} In two dimensions, a pair of scalar functions $\Phi_1$ and $\Phi_2$ defines a vector field $y^*_\Phi$ through~\eqref{eq:stream-representation}. Theorem~\ref{th:flux-maj} allows us  to choose any initial pair that satisfies the stated assumptions: $\Phi_i\in H^2(\Om_i)$, condition~\eqref{eq:nonnegative}, and $\Phi_1=\Phi_2$ on $\M^v_0$. Thus, the initial pair is to our choice, not something determined by the method used to compute $v$. In our example below, we choose $v=u_h$ and $\Phi_{\mathrm{init}}=\{0, 0\}$. We then evaluate $\Maj_\Phi(u_h,\Phi_{\mathrm{init}},\psi)$. It gives an upper bound for the error without requiring the exact solution. If the bound is small enough for the desired accuracy, we accept $u_h$ and its corresponding flux.
		
		\item \textbf{Improve the flux if needed.} If the initial bound is too large, we keep $u_h$ fixed and adjust the stream functions to reduce the majorant. We use Bell finite elements, which represent each $\Phi_i$ by smooth polynomials: their derivatives are sufficiently regular for computing the flux and its contribution along the obstacle. Throughout this adjustment, the stream functions must satisfy condition~\eqref{eq:nonnegative} and the equality $\Phi_1=\Phi_2$ on $\M^{u_h}_0$, as required by Theorem~\ref{th:flux-maj}. The optimization must enforce both conditions, for example through a suitable choice of parameters or explicit constraints.
		
		\item \textbf{Check the improved bound.} We recompute the majorant using the optimized pair $\Phi_{\mathrm{opt}}$. If the bound is small enough, we accept $u_h$ with the corresponding flux. Otherwise we adjust the numeric solution $u_h$: refine the mesh, increase the approximation order, or use a different method to compute the solution, and repeat the estimate.
	\end{enumerate}

	\subsection{Examples}
	
	We consider the square domain
	$
	\Om=(0,a)\times(0,a),
	$
	with the obstacle located along the diagonal
	$$
	\M=\{(x,y)\in\R^2:\ x=y\}\cap\Om.
	$$
	The function $\psi$ is set to be zero. The  solution is given by
	\begin{equation*}
		u(x,y)=\operatorname{Re}\left[
		\left(\frac{x+y-a}{\sqrt2}
		+i\left|\frac{-x+y}{\sqrt2}\right|\right)^{3/2}
		\right],
		\label{eq:exact-solution}
	\end{equation*}
	
	if the boundary data are chosen as the trace of this solution,
	$\varphi=u|_{\partial\Om}$. Since $u$ is known explicitly,  it is possible to compute the actual error
	$\norm[\Om]{\grad(u_h-u)}^2$ and compare it with the estimate.
	The stream function that generates $\grad u$ is 
	\begin{equation*}
		\Phi_{\nabla u}(x,y)=
		\begin{cases}
			-\operatorname{Im}\left[
			\left(\frac{x+y-a}{\sqrt2}
			+i\left|\frac{-x+y}{\sqrt2}\right|\right)^{3/2}
			\right], & x<y,\\[1ex]
			\operatorname{Im}\left[
			\left(\frac{x+y-a}{\sqrt2}
			+i\left|\frac{-x+y}{\sqrt2}\right|\right)^{3/2}
			\right], & x>y.
		\end{cases}
		\label{eq:exact-stream-function}
	\end{equation*}
	
	The property~\eqref{eq:nonnegative} is satisfied, because
	
	$$
	[\Phi_{\nabla u}] = -2\operatorname{Im}\left[
	\left(\frac{x+y-a}{\sqrt2}
	+i\left|\frac{-x+y}{\sqrt2}\right|\right)^{3/2}
	\right] = 
	\begin{cases}
		-2^{1/4}(\sqrt{a-2x})^3, \qquad &x<a/2 \\
		0, \qquad &x>a/2,
	\end{cases}
	$$
	so jump is non-decreasing in direction $\boldsymbol \tau = \frac1{\sqrt 2}(1, 1)$.\\
	
	\begin{figure}[h]
		\centering
		\begin{minipage}{0.44\textwidth}
			
			\includegraphics[width=\linewidth]{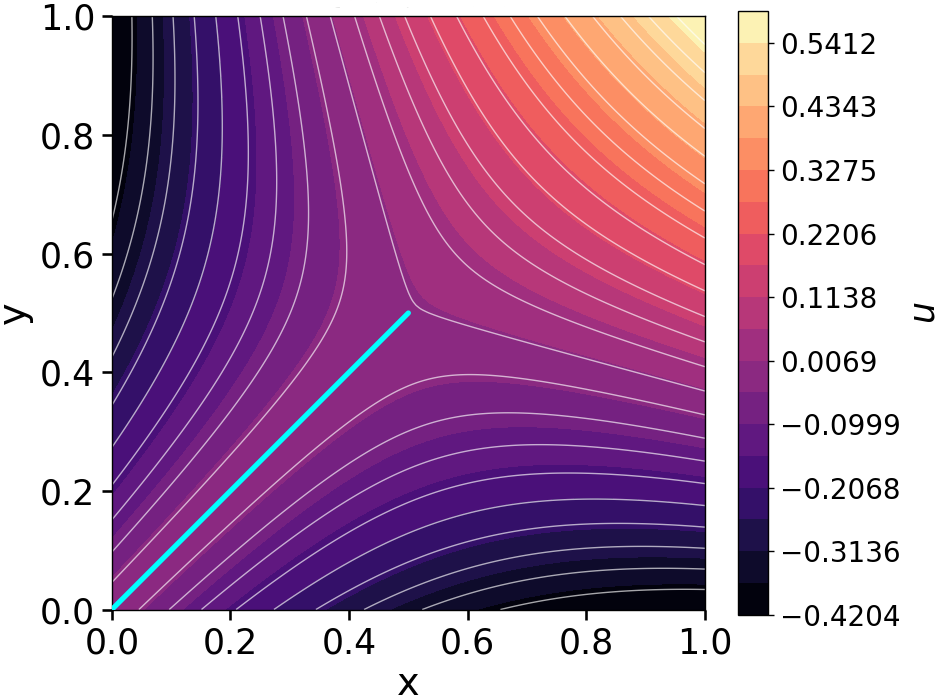}
			\includegraphics[width=\linewidth]{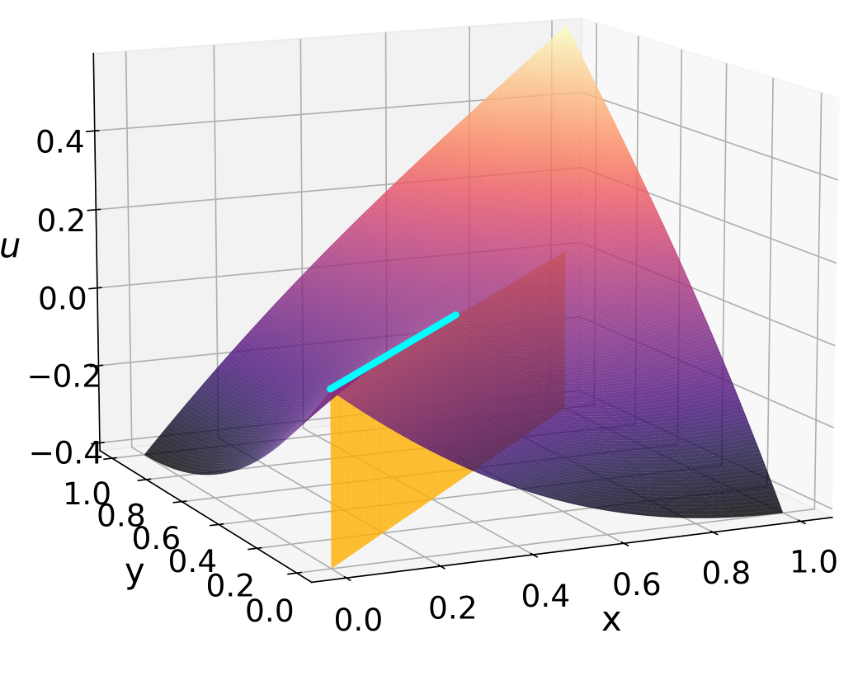}
		\end{minipage}\hfill
		\begin{minipage}{0.44\textwidth}
			
			\includegraphics[width=\linewidth]{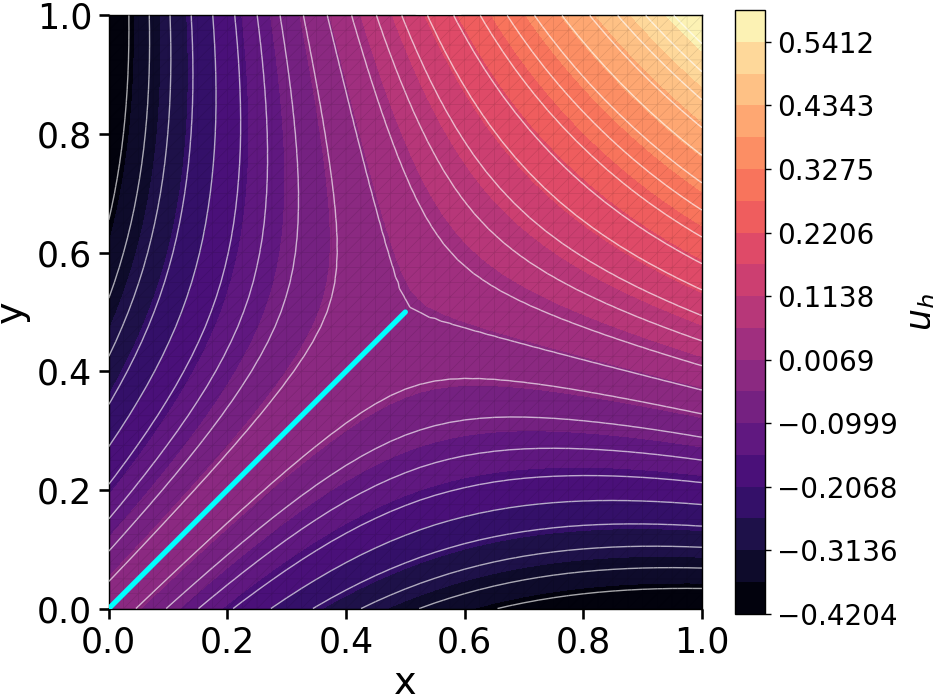}
			\includegraphics[width=\linewidth]{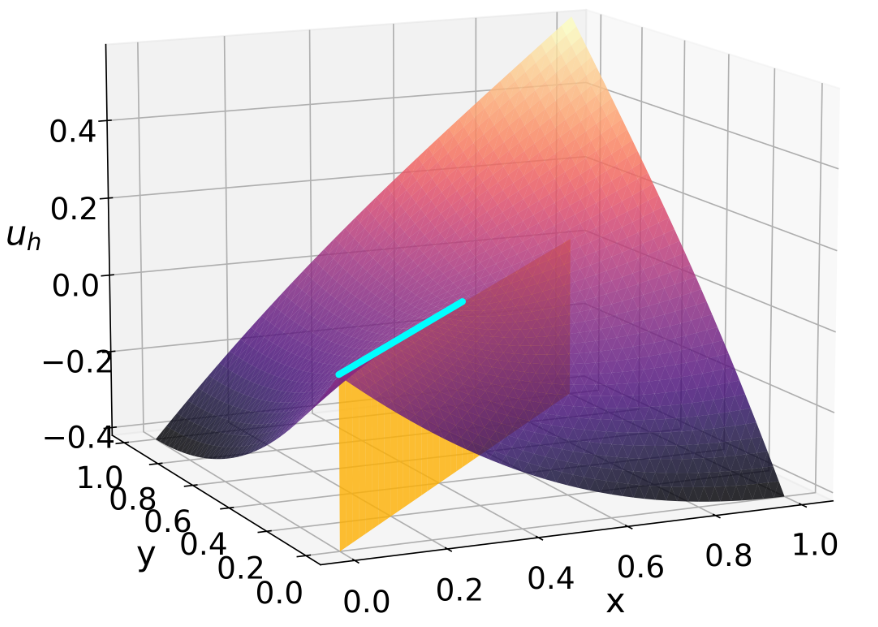}
		\end{minipage}
		\caption{The exact solution $u$ (left) and the numerical solution $u_h$ for $n=41$ (right). Cyan lines show the contact sets $\M_\psi^u$ and $\M_\psi^{u_h}$ respectively.}
		\label{fig:solution-comparison}
	\end{figure}
	
	The computational domain is triangulated using right triangles whose hypotenuses are parallel
	to the obstacle. The resulting mesh is denoted by $\mathcal T_h$. The characteristic parameter $h$
	is the leg length of the triangles and is related to $n$ by $h=\frac{1}{n-1}$,
	where $n$ is the number of points in the subdivision of a triangle side.
	The approximate solution $u_h$ is specified by its values at the mesh nodes and extended affinely
	over each triangle~\cite{zienkiewicz-taylor-zhu-2013}.
	The discrete functional is minimized by a coordinate relaxation method~\cite{glowinski-lions-tremolieres-1981}:
	the nodal values are updated sequentially in admissible directions, with the constraint
	$u_h\geq\psi$ additionally enforced at nodes on $\M$~\cite{nesterov-2012}.
	
		\begin{figure}[h]
		\centering
		\includegraphics[width=0.88\textwidth]{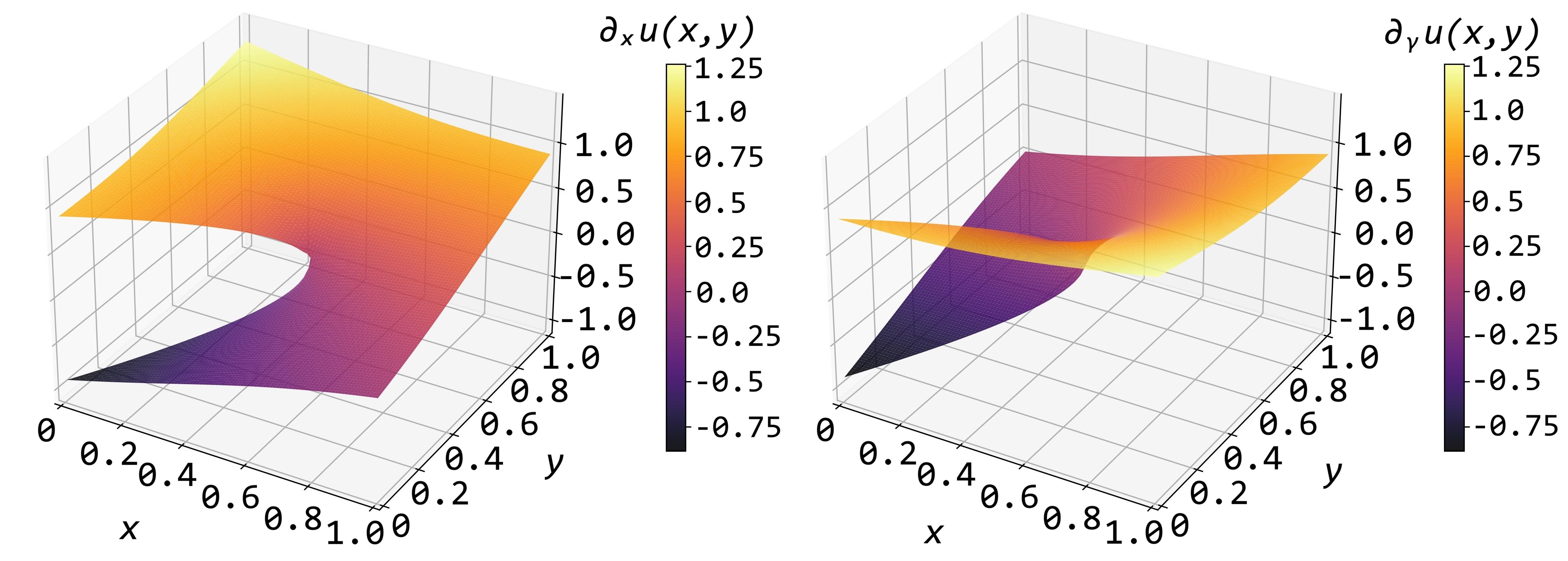}
		
		\vspace{0.5\baselineskip}
		
		\includegraphics[width=0.88\textwidth]{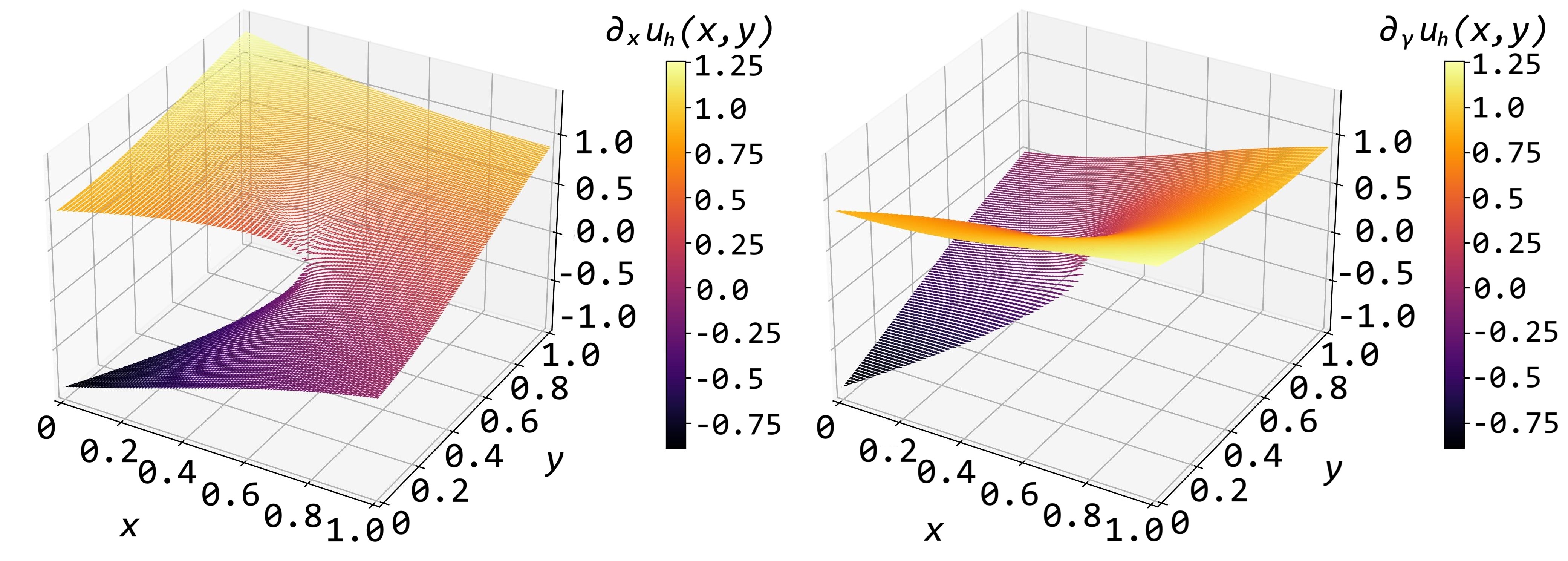}
		\caption{Components of the exact gradient $\grad u$ (top) and the numerical gradient $\grad u_h$ (bottom).}
		\label{fig:gradient-comparison}
	\end{figure}
	
	\subsection{Comparison of different estimates}
	The majorants differ substantially in the choice of space for the auxiliary field.
	Estimate~\eqref{eq:maj-AR}, derived in the earlier work, uses a field
	$q^* \in H(\Om_{1,2},\operatorname{div})$. This broader class may lead to overestimation
	because the divergence need not vanish. In the present paper, the auxiliary field $(\lambda_\Phi, y^*_\Phi)$
	is chosen directly from $Q^*_{\M}$.
	
	We consider two choices of $q^*$: the recovered flux $q^*=G_h\grad u_h$, and the optimized flux $q^*=q^*_{\mathrm{opt}}$
	obtained by minimizing the majorant with respect to the field coefficients.
	The operator $G_h$ averages over neighboring elements. For further details on the use of gradient
	recovery operators, see~\cite{zienkiewicz-zhu-1992,repin-book-2008}.
	For the majorant proposed in Theorem~\ref{th:flux-maj}, we construct a stream function $\Phi=\{\Phi_1,\Phi_2\}$.
	Since a sufficiently smooth approximation is required, Bell elements are used for $\Phi$:
	on each triangle element, the function value, two first derivatives, and three second derivatives
	are specified at each vertex, giving 18 degrees of freedom. This approximation is of class $C^1$, which guarantees $\Phi_i \in H^2(\Om_i)$. We take $\Phi_{\mathrm{init}}=0$ as the initial function
	and then minimize the majorant $\Maj_\Phi$ to get $\Phi_{\mathrm{opt}}$.
	
	The estimates are compared using the effectivity index
	\begin{equation*}
		\mathrm{Eff}_e(\operatorname{M}):=\sqrt{\operatorname{M}/\norm[\Om]{\grad(u_h-u)}^2},
	\end{equation*}
	where $\operatorname{M}$ denotes either $\Maj$ or $\Maj_\Phi$. Here index $e$ means error is measured in standard energy norm.
	For $\Maj_\Phi$ we also use the effectivity index in terms of other error measure
	\begin{equation*}
		\mathrm{Eff}_n(\Maj_\Phi):=\sqrt{\Maj_\Phi/(\norm[\Om]{\grad(u_h-u)}^2 + \norm[\Om]{p^* - y^*_\Phi}^2 + 2\int_{\M_0^v}[p^*\cdot n](v-\psi)d\mu)}.
	\end{equation*}
	The guaranteed nature of the estimate implies $\mathrm{Eff}_{e,n}(\operatorname{M})\geq1$.
	
	The finite element solution $u_h$ is compared with the exact solution $u$
	in Figure~\ref{fig:solution-comparison}. Visual inspection shows that the numerical solution
	closely reproduces the exact solution even on a relatively coarse mesh ($n=41$).
	It reproduces the shape
	of the exact solution and preserves its characteristic behavior near the diagonal obstacle.
	The gradient comparison in Figure~\ref{fig:gradient-comparison} shows that the numerical scheme
	captures the main features of the flux. 
	
	Comparison of the results shows that the actual error $\norm[\Om]{\grad(u_h-u)}^2$
	decreases monotonically as the number of mesh nodes $n$ increases.
	This is consistent with the expected improvement in the numerical solution under mesh refinement
	and provides a natural basis for analyzing the behavior of the majorants.
	
	\begin{table}[h]
		\centering
		\footnotesize
		\setlength{\tabcolsep}{4pt}
		\caption{Majorant $\Maj$ components and effectivity with $q^*=G_h\grad u_h$}
		\label{tab:recovered-flux}
		\begin{tabular*}{\textwidth}{@{\extracolsep{\fill}}r|r|rrr|r}
			\toprule
			$n$ & LHS & \multicolumn{3}{c|}{RHS} & Eff. \\
			\midrule
			& $\norm[\Om]{\grad(u_h-u)}^2$ & $\majpart_1$ & $\majpart_2$ & $\majpart_3$ & $\mathrm{Eff}(\Maj)$ \\
			\midrule
			21  & $6.694\cdot10^{-3}$ & $1.294\cdot10^{-3}$ & $5.212\cdot10^{-2}$ & $1.411\cdot10^{-2}$ & 6.685 \\
			31  & $3.340\cdot10^{-3}$ & $5.628\cdot10^{-4}$ & $3.181\cdot10^{-2}$ & $1.016\cdot10^{-2}$ & 8.223 \\
			41  & $2.259\cdot10^{-3}$ & $3.147\cdot10^{-4}$ & $2.412\cdot10^{-2}$ & $7.888\cdot10^{-3}$ & 9.279 \\
			61  & $1.676\cdot10^{-3}$ & $1.390\cdot10^{-4}$ & $1.850\cdot10^{-2}$ & $5.244\cdot10^{-3}$ & 9.911 \\
			83  & $1.451\cdot10^{-3}$ & $7.405\cdot10^{-5}$ & $1.550\cdot10^{-2}$ & $3.891\cdot10^{-3}$ & 10.070 \\
			100 & $1.144\cdot10^{-3}$ & $5.025\cdot10^{-5}$ & $1.172\cdot10^{-2}$ & $3.491\cdot10^{-3}$ & 10.650 \\
			\bottomrule
		\end{tabular*}
		\par\smallskip
		\begin{minipage}{\linewidth}
			\centering
			\footnotesize
			$\majpart_1=\norm[\Om]{\grad u_h-q^*}^2$ ,
			$\majpart_2=\left(\sum_{i=1}^{2}C_{F,\Om_i}\norm[\Om_i]{\diver q^*}\right)^2$,
			$\majpart_3=2\int_{\M}[q^*\cdot\mathbf n]_{\M}(u_h-\psi)\,d\mu$.
		\end{minipage}
	\end{table}
	
	\begin{table}[h]
		\centering
		\footnotesize
		\setlength{\tabcolsep}{4pt}
		\caption{Majorant $\Maj$ components and effectivity with $q^*=q^*_{\mathrm{opt}}$}
		\label{tab:optimized-flux}
		\begin{tabular*}{\textwidth}{@{\extracolsep{\fill}}r|r|rrr|r}
			\toprule
			$n$ & LHS & \multicolumn{3}{c|}{RHS} & Eff. \\
			\midrule
			& $\norm[\Om]{\grad(u_h-u)}^2$ & $\majpart_1$ & $\majpart_2$ & $\majpart_3$ & $\mathrm{Eff}(\Maj)$ \\
			\midrule
			21  & $6.694\cdot10^{-3}$ & $2.345\cdot10^{-3}$ & $3.646\cdot10^{-3}$ & $1.245\cdot10^{-4}$ & 4.211 \\
			31  & $3.340\cdot10^{-3}$ & $1.535\cdot10^{-3}$ & $7.026\cdot10^{-4}$ & $1.669\cdot10^{-4}$ & 5.914 \\
			41  & $2.259\cdot10^{-3}$ & $1.073\cdot10^{-3}$ & $4.356\cdot10^{-4}$ & $1.799\cdot10^{-4}$ & 6.743 \\
			61  & $1.676\cdot10^{-3}$ & $8.104\cdot10^{-4}$ & $2.679\cdot10^{-4}$ & $1.687\cdot10^{-4}$ & 7.724 \\
			83  & $1.451\cdot10^{-3}$ & $7.066\cdot10^{-4}$ & $2.064\cdot10^{-4}$ & $1.669\cdot10^{-4}$ & 8.273 \\
			100 & $1.144\cdot10^{-3}$ & $5.528\cdot10^{-4}$ & $1.479\cdot10^{-4}$ & $2.296\cdot10^{-4}$ & 8.826 \\
			\bottomrule
		\end{tabular*}
		\par\smallskip
		\begin{minipage}{\linewidth}
			\centering
			\footnotesize
			$\majpart_1=\norm[\Om]{\grad u_h-q^*}^2$ ,
			$\majpart_2=\left(\sum_{i=1}^{2}C_{F,\Om_i}\norm[\Om_i]{\diver q^*}\right)^2$,
			$\majpart_3=2\int_{\M}[q^*\cdot\mathbf n]_{\M}(u_h-\psi)\,d\mu$.
		\end{minipage}
	\end{table}
	
	\begin{table}[h]
		\centering
		\footnotesize
		\setlength{\tabcolsep}{4pt}
		\renewcommand{\arraystretch}{1.15}
		\caption{Majorant $\Maj_\Phi$ components and effectivity for the initial stream functions $\Phi_{\mathrm{init}}$.}
		\label{tab:stream-init}
		\begin{tabular}{r|rrr|r|rr}
			\toprule
			$n$ & \multicolumn{3}{c|}{LHS} & RHS & \multicolumn{2}{c}{Eff.} \\
			\midrule
			& $\norm[\Om]{\grad(u-u_h)}^2$ & $\norm[\Om]{p^*-y^*_{\Phi_{\mathrm{init}}}}^2$ &
			$\int_{\M^v_0} [p^*\cdot \boldsymbol n](v-\psi)\,d\mu$ &
			$\norm[\Om]{\grad v-y^*_{\Phi_{\mathrm{init}}}}^2$ & $\mathrm{Eff}_n(\Maj_\Phi)$ & $\mathrm{Eff}_e(\Maj_\Phi)$ \\
			\midrule
			21  & $3.331\cdot10^{-3}$ & $2.292\cdot10^{-2}$ & $4.789\cdot10^{-18}$ & $2.949\cdot10^{-2}$ & 1.060 & 2.975 \\
			31  & $1.666\cdot10^{-3}$ & $3.467\cdot10^{-2}$ & $3.211\cdot10^{-18}$ & $3.797\cdot10^{-2}$ & 1.022 & 4.774 \\
			41  & $1.128\cdot10^{-3}$ & $4.435\cdot10^{-2}$ & $2.208\cdot10^{-18}$ & $4.659\cdot10^{-2}$ & 1.012 & 6.427 \\
			61  & $8.373\cdot10^{-4}$ & $6.868\cdot10^{-2}$ & $3.642\cdot10^{-7}$   & $7.035\cdot10^{-2}$ & 1.006 & 9.166 \\
			83  & $7.250\cdot10^{-4}$ & $1.187\cdot10^{-1}$ & $3.978\cdot10^{-7}$   & $1.202\cdot10^{-1}$ & 1.003 & 12.874 \\
			100 & $5.717\cdot10^{-4}$ & $1.402\cdot10^{-1}$ & $2.570\cdot10^{-7}$   & $1.413\cdot10^{-1}$ & 1.002 & 15.724 \\
			\bottomrule
		\end{tabular}
	\end{table}
	
	\begin{table}[h]
		\centering
		\footnotesize
		\setlength{\tabcolsep}{4pt}
		\renewcommand{\arraystretch}{1.15}
		\caption{Majorant $\Maj_\Phi$ components and effectivity for the optimized stream functions $\Phi_{\mathrm{opt}}$.}
		\label{tab:stream-opt}
		\begin{tabular}{r|rrr|r|rr}
			\toprule
			$n$ & \multicolumn{3}{c|}{LHS} & RHS & \multicolumn{2}{c}{Eff.} \\
			\midrule
			& $\norm[\Om]{\grad(u-u_h)}^2$ & $\norm[\Om]{p^*-y^*_{\Phi_{\mathrm{opt}}}}^2$ &
			$\int_{\M^v_0} [p^*\cdot \boldsymbol n](v-\psi)\,d\mu$ &
			$\norm[\Om]{\grad v-y^*_{\Phi_{\mathrm{opt}}}}^2$ & $\mathrm{Eff}_n(\Maj_\Phi)$ & $\mathrm{Eff}_e(\Maj_\Phi)$ \\
			\midrule
			21  & $3.331\cdot10^{-3}$ & $1.266\cdot10^{-3}$ & $4.789\cdot10^{-18}$ & $7.842\cdot10^{-3}$ & 1.306 & 1.534 \\
			31  & $1.666\cdot10^{-3}$ & $1.063\cdot10^{-3}$ & $3.211\cdot10^{-18}$ & $4.358\cdot10^{-3}$ & 1.264 & 1.617 \\
			41  & $1.128\cdot10^{-3}$ & $1.159\cdot10^{-3}$ & $2.208\cdot10^{-18}$ & $3.400\cdot10^{-3}$ & 1.219 & 1.736 \\
			61  & $8.373\cdot10^{-4}$ & $1.103\cdot10^{-3}$ & $3.642\cdot10^{-7}$   & $2.774\cdot10^{-3}$ & 1.196 & 1.820 \\
			83  & $7.250\cdot10^{-4}$ & $1.105\cdot10^{-3}$ & $3.978\cdot10^{-7}$   & $2.555\cdot10^{-3}$ & 1.181 & 1.877 \\
			100 & $5.717\cdot10^{-4}$ & $1.077\cdot10^{-3}$ & $2.570\cdot10^{-7}$   & $2.224\cdot10^{-3}$ & 1.161 & 1.972 \\
			\bottomrule
		\end{tabular}
	\end{table}

	For the recovered flux $q^*=G_h\grad u_h$, the estimate is conservative:
	the effectivity index lies approximately in the range $6.69$--$10.65$.
	This case is close to practical computations, where the exact flux is unknown
	and must be recovered from the numerical solution. The bound is large mainly because
	the recovered flux is not divergence-free; the contribution measuring this divergence
	dominates the estimate. The contribution from the obstacle contact also becomes noticeable.
	
	Optimizing the vector flux improves the results. For $q^*=q^*_{\mathrm{opt}}$,
	the effectivity index is lower than for the recovered flux and ranges approximately from $4.21$ to $8.83$.
	Optimization substantially reduces both the divergence-related contribution and the contribution
	from the obstacle contact. This shows that adjusting the flux to the computed solution can make
	the error bound more accurate.
	
	The stream-function results are evaluated using two effectivity indices. In the natural norm,
	the index $\mathrm{Eff}_n(\Maj_\Phi)$ remains close to one for both the initial flux $y^*_{\Phi_{\mathrm{init}}}$ and the
	optimized flux $y^*_{\Phi_{\mathrm{opt}}}$, on coarse and fine meshes alike
	(Tables~\ref{tab:stream-init} and~\ref{tab:stream-opt}). The initial flux is a relatively poor
	approximation of the exact flux, whereas optimization brings it closer. The near-unit natural-norm
	indices show that the majorant remains sharp for both flux choices.
	
	The standard-energy index $\mathrm{Eff}_e(\Maj_\Phi)$ gives a different picture for the initial flux: it is $2.975$ on the
	coarsest mesh and rises to $15.724$ on the finest mesh. Optimizing the stream functions reduces
	this index to $1.534$--$1.972$ across the tested meshes. Thus, measuring the error in the natural
	norm yields a sharp estimate whether the chosen flux is close to or far from the exact flux.
	By contrast, the standard-energy estimate can be substantially less sharp when the initial flux is used without optimization.
	
	\subsection{Error localization and mesh adaptation}
	
\begin{figure}[h]
		\centering
		\includegraphics[width=0.72\textwidth]{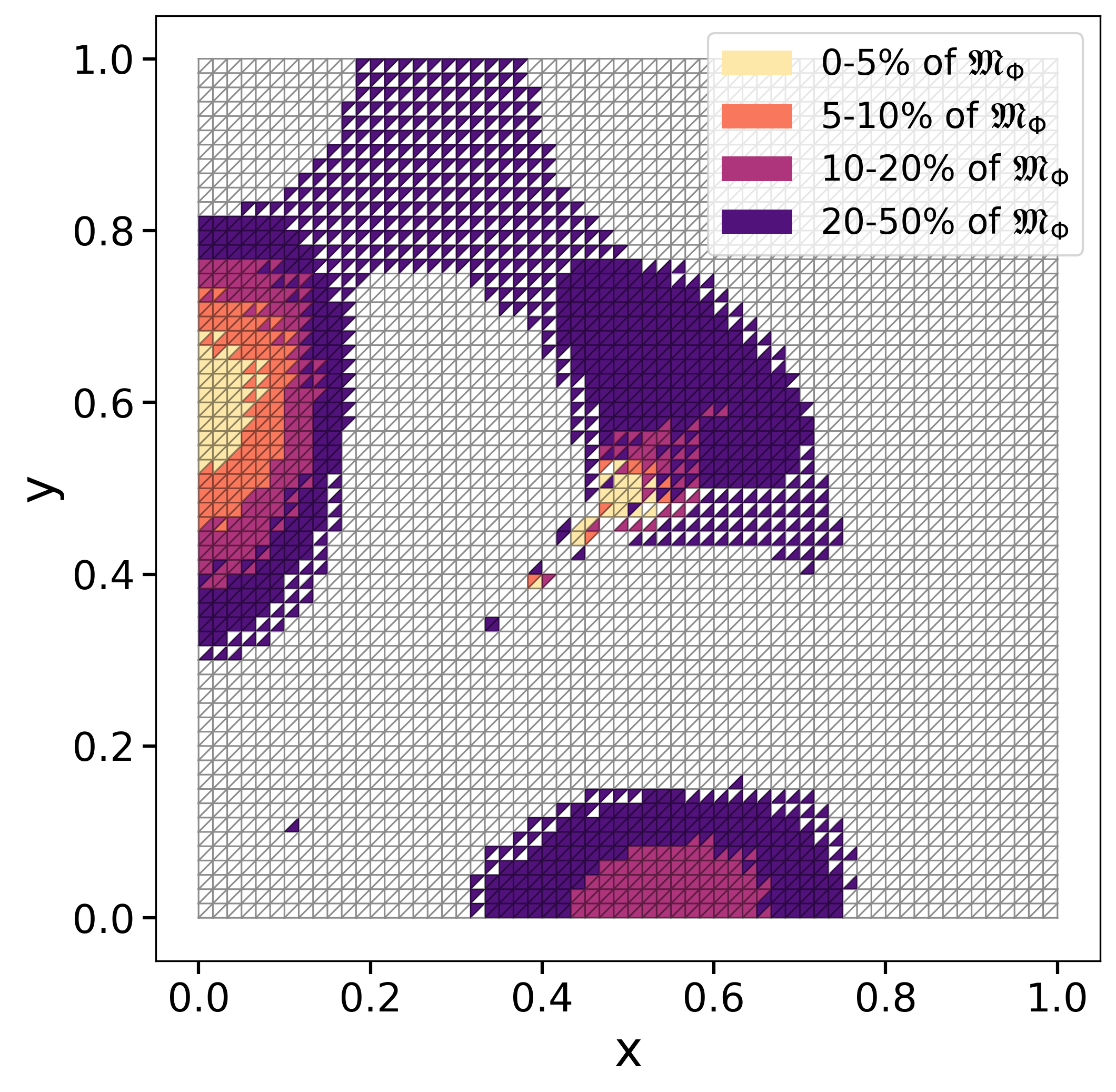}
		\caption{Spatial distribution of the elementwise contributions $\eta(T)$ to the majorant.}
		\label{fig:error-indication}
	\end{figure}

	In context of FEM-type approximations functional error estimates can be used for mesh refinement. Below we briefly discuss this point.
	Let $\mathcal T_h$ be a triangulation, and let
	$y^*_{\Phi,i}=(\partial_{x_2}\Phi_i,-\partial_{x_1}\Phi_i)$ in $\Om_i$.
	The estimate \ref{eq:maj-divless} admins a natural decomposition on local computable quantities
	\begin{equation*}
		\eta(T):=\norm[T]{\grad u_h-y^*_\Phi}^2,
		\qquad
		\Maj_\Phi(u_h,\Phi,\psi)=\sum_{T\in\mathcal T_h}\eta(T).
	\end{equation*}
	Theorem \ref{th:flux-maj} guarantees that
	\[
	\norm[\Om]{\grad(u_h-u)}^2+\norm[\Om]{p^*-y^*_\Phi}^2
	+2\int_{\M^{u_h}_0}[p^*\cdot\mathbf n]_{\M}(u_h-\psi)\,d\mu
	\leq\sum_{T\in\mathcal T_h}\eta(T).
	\]
	The values $\eta(T)$ indicate contributions of local errors associated with elements.
	Figure~\ref{fig:error-indication} shows their distribution over the mesh.
	
	For the mesh refinement we applied, a greedy marking strategy that ranks the elements by decreasing $\eta(T)$
	and marks them until their cumulative contribution reaches a prescribed fraction of $\Maj_\Phi$.
	This is the D\"orfler marking strategy~\cite{dorfler-rumpf-1998}.
	The colors in Figure~\ref{fig:error-indication} denote successive groups of elements ordered by decreasing $\eta(T)$. The groups correspond to the cumulative-contribution intervals $0$--$5\%$, $5$--$10\%$, $10$--$20\%$, and $20$--$50\%$ of $\Maj_\Phi$, respectively.
	Thus, the figure shows where the majorant is concentrated, while the marking rule selects a set
	of elements whose combined contributions meet the chosen threshold. These marked elements are the first candidates for the mesh refinement.

		
			
			
	
		
		
		
	
	\hyphenrules{english}
	



	\vskip 1 cm \footnotesize
	\begin{flushleft}
		Darya~E.~Apushkinskaya, Semyon~S.~Borunov \\ 
		S.~M.~Nikol'skii Mathematical Institute\\ 
		RUDN University \\ 
		6 Miklukho-Maklaya St,\\ 
		117198 Moskow, Russian Federation \\ 
		E-mails: apushkinskaya@gmail.com, semborunov@yandex.ru 
	\end{flushleft}
	
	\begin{flushleft}
		Sergey.~I.~Repin \\
		Steklov Institute of Mathematics\\
		at St. Petersburg\\
		Russian Academy of Sciences \\ 
		Fontanka 27,\\ 
		191023 St. Petersburg, Russian Federation\\ 
		E-mail: repin@pdmi.ras.ru
	\end{flushleft}
	
\end{document}